\documentclass[11pt,reqno]{amsart}
\usepackage[T1]{fontenc}
\usepackage{lmodern}
\usepackage{amsmath,amssymb,amsthm,mathtools}
\usepackage[letterpaper,textwidth=6.12in,textheight=8.88in,
            centering,headheight=14pt,headsep=16pt]{geometry}
\usepackage[expansion=false]{microtype}
\usepackage{enumitem}
\usepackage[hidelinks,pdfencoding=auto,psdextra]{hyperref}
\hypersetup{
  pdftitle={A smooth metric without local C\texttwosuperior{} isometric immersions in R\textthreesuperior{}},
  pdfauthor={Yong Luo and Qi Wang},
  pdfsubject={The Darboux equation and local isometric immersion of Riemannian surfaces},
  pdfkeywords={Local isometric immersions, Darboux equation,
    Monge\textendash{}Amp\`ere equations of mixed type,
    partial Legendre transform, one-sided regularity}
}

\numberwithin{equation}{section}
\newtheorem{theorem}{Theorem}[section]
\newtheorem{proposition}[theorem]{Proposition}
\newtheorem{lemma}[theorem]{Lemma}
\newtheorem{corollary}[theorem]{Corollary}
\theoremstyle{definition}
\newtheorem{definition}[theorem]{Definition}

\DeclareMathOperator{\cof}{cof}
\DeclareMathOperator{\supp}{supp}
\DeclareMathOperator{\diag}{diag}
\DeclareMathOperator{\Id}{Id}
\newcommand{\R}{\mathbb{R}}
\newcommand{\N}{\mathbb{N}}
\newcommand{\Eu}{g_{\mathrm E}}
\newcommand{\II}{\mathrm{II}}
\newcommand{\dd}{\mathrm{d}}
\allowdisplaybreaks[2]
\title[Local \(C^2\) isometric immersions in \(\R^3\)]
      {A smooth metric without local \(C^2\)\\isometric immersions in \(\R^3\)}
\author[Yong Luo]{Yong Luo}
\address[Yong Luo]{Mathematical Science Research Center,
  Chongqing University of Technology, Chongqing 400054, China}
\email{\href{mailto:yongluo-math@cqut.edu.cn}{yongluo-math@cqut.edu.cn}}

\author[Qi Wang]{Qi Wang\textsuperscript{*}}
\address[Qi Wang]{Mathematical Science Research Center,
  Chongqing University of Technology, Chongqing 400054, China}
\email{\href{mailto:qiwang@stu.cqut.edu.cn}{qiwang@stu.cqut.edu.cn}}
\thanks{\textsuperscript{*}\,\textit{Corresponding author}\enspace
  Qi Wang (\href{mailto:qiwang@stu.cqut.edu.cn}{qiwang@stu.cqut.edu.cn}).}

\date{}

\begin{document}
\begin{abstract}
We construct a \(C^\infty\) Riemannian metric on \((-1,1)^2\) that
agrees with the Euclidean metric to all orders at the origin but
admits no \(C^2\) isometric immersion into \(\R^3\) on any neighborhood
of the origin. Its Gaussian curvature takes both signs in every such
neighborhood. We use one-sided regularity for the Darboux equation
to derive a higher-order compatibility condition for the height
function at the vertex of a wedge. A suitable conformal perturbation
supported in the wedge violates this condition.
\end{abstract}
\maketitle
\vspace{-0.8\baselineskip}

\section{Introduction}\label{sec:intro}

Let \(g\) be a \(C^\infty\) Riemannian metric on a surface \(M\), and let \(p\in M\).
Does there exist a neighborhood \(U\) of \(p\) and a \(C^2\) isometric immersion
\(I\colon(U,g)\to\R^3\)?

In local coordinates \((x^1,x^2)\) on \(U\), the isometry equations are
\begin{equation}\label{eq:intro-isometry}
  \langle\partial_i I,\partial_j I\rangle=g_{ij},
  \qquad 1\leq i\leq j\leq2,
\end{equation}
where \(\langle\cdot,\cdot\rangle\) denotes the Euclidean inner product on \(\R^3\).
Since \(g\) is positive definite, every \(C^1\) solution of \eqref{eq:intro-isometry}
is locally an embedding.

Let \(I\) be a \(C^2\) solution of \eqref{eq:intro-isometry}, \(N\) a unit normal
field along \(I\), and \(\II\) the corresponding second fundamental form. Fix
\(e=N(p)\) and consider the height function \(z=\langle I,e\rangle\). The Gauss
formula gives \(\nabla_g^2z=\langle N,e\rangle\II\). Since
\(\langle N,e\rangle^2=1-|\dd z|_g^2\), taking determinants and applying the Gauss
equation yields the Darboux equation (Lemma~\ref{lem:gauss})
\begin{equation}\label{eq:intro-darboux}
  \det(\nabla_g^2z)=K\det(g_{ij})\bigl(1-|\dd z|_g^2\bigr),
\end{equation}
where \(K\) is the Gaussian curvature of \(g\).

Set \(\Omega_\pm=\{\pm K>0\}\) and \(\Sigma=\{K=0\}\). Since \(\dd z(p)=0\),
we have \(|\dd z|_g<1\) near \(p\). In this neighborhood, the linearization of
\eqref{eq:intro-darboux} at \(z\) is elliptic in \(\Omega_+\), hyperbolic in
\(\Omega_-\), and degenerate on \(\Sigma\).

A local \(C^\infty\) isometric embedding into \(\R^3\) exists if \(K(p)\ne0\)~\cite{HanHong2006}
or if \(K(p)=0\) and \({\dd K(p)\ne0}\)~\cite{NakamuraMaeda1989}. For results at
finite regularity in the latter case, see Lin~\cite{Lin1986} and Han~\cite{Han2005}.
Further existence results under various assumptions on \(K\) and its zero set can be
found in~\cite{HanHongLin2003,HanKhuri2010,Khuri2007Degenerate,Khuri2007Finite,Lin2016}.
Lin~\cite{Lin1985} proved that \(K\geq0\) near \(p\) suffices for the existence of
a local \(C^2\) isometric embedding.

Thus, for a \(C^\infty\) Riemannian metric, local \(C^2\) solvability of
\eqref{eq:intro-isometry} can fail only at a point \(p\) satisfying
\begin{equation}\label{eq:intro-necessary}
  p\in\partial\Omega_-,\qquad \dd K(p)=0.
\end{equation}

Pogorelov~\cite{Pogorelov1971} constructed a \(C^{2,1}\) Riemannian metric with
sign-changing Gaussian curvature for which no local \(C^2\) isometric embedding into
\(\R^3\) exists at a point. Nadirashvili and Yuan~\cite{NadirashviliYuan2008}
obtained a similar counterexample with nonnegative Gaussian curvature, showing that
Lin's theorem~\cite{Lin1985} does not extend to \(C^{2,1}\) metrics.

In the same paper~\cite[p.~320]{NadirashviliYuan2008}, Nadirashvili and Yuan asked
whether every \(C^\infty\) Riemannian metric on a surface admits a local \(C^\infty\),
or even a \(C^2\), isometric embedding into \(\R^3\). Recently, OpenAI~\cite{OpenAI2026}
gave a negative answer to the \(C^\infty\) question.

Our main theorem shows that even a local \(C^2\) isometric immersion into
\(\R^3\) need not exist.

\medskip
\begin{theorem}\label{th:main}
There exists a \(C^\infty\) Riemannian metric \(g\) on \((-1,1)^2\) which agrees with
the Euclidean metric \(\Eu\) to infinite order at \(o=(0,0)\) and admits no \(C^2\)
isometric immersion into \(\R^3\) on any neighborhood of \(o\). Moreover,
\(o\in\partial\Omega_+\cap\partial\Omega_-\).
\end{theorem}

The map \(I_0(x^1,x^2)=(x^1,x^2,0)\) satisfies \eqref{eq:intro-isometry} to every
order at \(o\). In particular, local \(C^2\) solvability of \eqref{eq:intro-isometry}
is not determined by the infinite jet of the metric at a point.

\medskip
The main difficulty in ruling out \(C^2\) isometric immersions is that our
obstruction requires higher-order Taylor expansions of the height function \(z\),
which is a priori only \(C^2\). In Section~\ref{sec:coordinates}, we reduce the
Darboux equation~\eqref{eq:intro-darboux} to a first-order quasilinear system of
conservation laws by a partial Legendre transform and a change of dependent
variables. In Section~\ref{sec:onesided}, weighted elliptic estimates and energy
estimates for finite differences yield one-sided regularity for the transformed
variables and hence for \(z\). We apply this result in suitable semigeodesic
coordinates to a class of metrics for which \(K\) changes sign across the unit
circle.

In Section~\ref{sec:wedge}, we propagate this regularity along characteristics up
to the edges of a wedge. Since the two regions of regularity overlap arbitrarily
close to the vertex, the one-sided Taylor polynomials of \(z\) there coincide. For a suitable conformal perturbation supported in the wedge,
integration along a characteristic leads to a contradiction. In
Section~\ref{sec:square}, mollification and a Baire category argument yield smooth
metrics on a square for which~\eqref{eq:intro-darboux} has no \(C^2\) solution
satisfying the cone condition~\eqref{eq:cone}. A rescaling and gluing argument,
together with Lemma~\ref{lem:gauss}, completes the proof of Theorem~\ref{th:main}.

\section{The Darboux equation and the partial Legendre transform}\label{sec:coordinates}

Write \(\N=\{1,2,\ldots\}\). In local coordinates \(x=(x^1,x^2)\) we sum over
repeated indices. Subscripts on scalar functions denote partial derivatives. Write
\(\Delta_g=\operatorname{div}_g\nabla_g\), \(\Delta=\Delta_{\Eu}\), and
\(A:B=A^{ij}B_{ij}\). For a symmetric matrix \(H\), \(\dd(\det)_H(B)=\cof(H):B\).

\begin{definition}\label{def:cone}
For a \(C^2\) metric \(g\) and a \(C^2\) function \(z\), set
\[
  H=\nabla_g^2z,\qquad H_{ij}=z_{ij}-\Gamma^k_{ij}z_k,\qquad E=1-g^{ij}z_i z_j.
\]
The Darboux operator is
\begin{equation}\label{eq:darboux}
  \mathcal F_g(z)=\det H-K_g\det(g_{ij})E.
\end{equation}
In the coordinates \((X,Y)\) on the square we impose, for \(\omega>0\), the
inequalities
\begin{equation}\label{eq:cone}
  E>0,\qquad H_{YY}\ne0,\qquad |H_{XX}|+|H_{XY}|\le\omega |H_{YY}|.
\end{equation}
\end{definition}

Under a coordinate change both terms in \eqref{eq:darboux} acquire the same squared
Jacobian factor. Since \(\mathcal F_g(-z)=\mathcal F_g(z)\), on a connected set
satisfying \eqref{eq:cone} we may choose the sign of \(z\) so that \(H_{YY}>0\).

Fix the closed squares
\[
  S_0=[-\tfrac{1}{10},\tfrac{1}{10}]^2,\qquad
  D=[-\tfrac{5}{2},\tfrac{5}{2}]^2,\qquad
  S=[-3,3]^2,\qquad S^+=[-4,4]^2.
\]
On a closed square, \(C^k\) means that the interior derivatives through order \(k\)
extend continuously to the boundary. The \(C^k\) norm is the maximum of their
supremum norms. For \(C^{k,1}\), add the largest Lipschitz seminorm among derivatives
of order \(k\). Vector and matrix norms are Euclidean. We use \(H^j=W^{j,2}\) for
Sobolev spaces and write \(A\Subset B\) if \(\overline A\) is a compact subset of the
open set \(B\).

\subsection{Height functions and rescaling}

\begin{lemma}\label{lem:gauss}
Let \(I\colon(U,g)\to\R^3\) be a \(C^2\) isometric immersion of a coordinate disk
with \(g\in C^2\). For each fixed unit vector \(e\), the height
\(z=\langle I,e\rangle\) satisfies \(\mathcal F_g(z)=0\). If a smoothly bounded disk
\(B\Subset U\) has \(K_g<0\) in \(B\) and \(K_g=0\) on \(\partial B\), the second
fundamental form has rank one at some point of \(\partial B\) (cf.~Nadirashvili and
Yuan~\cite[\S2, Step~3]{NadirashviliYuan2002}).
\end{lemma}
\begin{proof}
Set \(I_i=\partial_i I\), \(N=(I_1\times I_2)/|I_1\times I_2|\in C^1\) and
\(\II_{ij}=\langle I_{ij},N\rangle\). Differentiating the isometry equations gives
\(I_{ij}=\Gamma^k_{ij}I_k+\II_{ij}N\).

Test the distributional identity \(\partial_1 I_{22}-\partial_2 I_{12}=0\) against
\(\varphi I_1\) for \(\varphi\in C_c^\infty\). Since \(I_{ij}\) is continuous, we may
approximate the test field in \(C^1\) by smooth fields with a common compact support.
Tangential projection gives the covariant derivative, with
\(R(U,V)=[\nabla_U,\nabla_V]-\nabla_{[U,V]}\). Integrating the normal terms by parts
using \(\langle N,\partial_i(\varphi I_1)\rangle=\varphi\,\II_{i1}\) gives
\[
  0=\int\varphi\bigl(\langle R(\partial_1,\partial_2)\partial_2,\partial_1\rangle_g-\det\II\bigr)
  =\int\varphi\bigl(K_g\det(g_{ij})-\det\II\bigr).
\]
Thus \(\det\II=K_g\det(g_{ij})\) pointwise by continuity. Since
\(H=\langle N,e\rangle\II\) and \(E=\langle N,e\rangle^2\), we have
\(\mathcal F_g(z)=0\).

If \(\II\) vanishes on \(\partial B\), differentiating \(\langle N,I_i\rangle=0\) and
\(|N|^2=1\) along the boundary gives \(\dd N|_{T\partial B}=0\). Thus \(N\equiv e_0\)
on \(\partial B\), so \(z=\langle I,e_0\rangle\) is constant there and has an
interior extremum. At that point, \(E=1\) and \(H=D^2z\) is semidefinite,
contradicting \(\det H=K_g\det(g_{ij})<0\). Thus \(\II\ne0\) at some boundary point,
where \(\det\II=0\), giving rank one.
\end{proof}

For a smooth local diffeomorphism \(\varphi\) and a constant \(\lambda>0\), set
\(\widetilde g=\lambda^{-2}\varphi^*g\) and
\(\widetilde z=\lambda^{-1}z\circ\varphi\). Naturality of the connection and its
invariance under constant rescaling give
\begin{equation}\label{eq:scaling}
  |\dd\widetilde z|_{\widetilde g}=|\dd z|_g\circ\varphi,\qquad
  \nabla^2_{\widetilde g}\widetilde z=\lambda^{-1}\varphi^*H,\qquad
  K_{\widetilde g}=\lambda^2 K_g\circ\varphi.
\end{equation}

\subsection{The partial Legendre transform}

\begin{lemma}\label{lem:flux}
In semigeodesic coordinates \((\xi,y)\), write \(g=a^2\dd\xi^2+\dd y^2\) with \(a>0\)
of class \(C^2\). Suppose \(z\in C^2\) satisfies \(\mathcal F_g(z)=0\), \(E>0\) and
\(H_{yy}>0\). Since \(z_{yy}=H_{yy}\), the change \(\zeta=z_y\) has a local inverse
\(y=v(\xi,\zeta)\). The partial Legendre transform in \(y\) is \(\zeta v-z(\xi,v)\),
whose \(\zeta\)-derivative is \(v\). Evaluate functions of \((\xi,y)\) and their
derivatives at \((\xi,v)\). Put \(p(\xi,\zeta)=(z_\xi/a)(\xi,v(\xi,\zeta))\),
\(d=1-\zeta^2\) and \(E=d-p^2\).
At fixed \(\zeta\) we choose \(q\) so that \(\mathcal H=E^{-1/2}\) satisfies
\(\mathcal H_q=p\). Set
\[
  q=\int_0^p(d-u^2)^{-3/2}\,\dd u=\frac{p}{d\sqrt E},\qquad
  \mathcal H(\zeta,q)=\frac{\sqrt{1+d^2q^2}}{\sqrt d}.
\]
Then \(W=(v,q)\in C^1\) and
\begin{equation}\label{eq:flux}
  W_\xi+\partial_\zeta[F(\xi,\zeta,W(\xi,\zeta))]=0,\qquad
  F=(a\mathcal H_q,a_y\mathcal H).
\end{equation}
In \eqref{eq:flux}, \(\partial_\zeta\) acts on the composite flux. At fixed
\((\xi,\zeta)\) the Jacobian matrix of \(F\) with respect to \(W\) is
\begin{equation}\label{eq:matrix}
  A=F_W=\begin{pmatrix}b&\mu\\ \nu&b\end{pmatrix},\qquad
  b=a_y p,\quad \mu=a d^{3/2}(1+d^2q^2)^{-3/2},\quad \nu=-a\mathcal H K_g.
\end{equation}
\end{lemma}
\begin{proof}
Since \(H_{\xi y}=z_{\xi y}-b\) and \(H_{\xi\xi}=z_{\xi\xi}-a_\xi p+aa_y\zeta\),
differentiating \(z_\xi(\xi,v)=ap\) and \(z_y(\xi,v)=\zeta\) gives
\[
  H\begin{pmatrix}1&0\\v_\xi&v_\zeta\end{pmatrix}
  =\begin{pmatrix}a(p_\xi+a_y\zeta)&a p_\zeta\\-b&1\end{pmatrix}.
\]
Hence \(v_\zeta=1/H_{yy}\) and \(v_\xi+bv_\zeta=-H_{\xi y}/H_{yy}=-ap_\zeta\).
Since \(1+d^2q^2=d/E\) and \(q_p=E^{-3/2}\) at fixed \(\zeta\), we have
\(\mathcal H=E^{-1/2}\), \(\mathcal H_q=p\) and \(\mathcal H_{qq}=E^{3/2}\).
Thus \(v_\xi+\partial_\zeta(a\mathcal H_q)=0\) and \(p_\xi=E^{3/2}q_\xi\).

Taking determinants and using \(E_\zeta=-2(\zeta+pp_\zeta)\) and \(K_g=-a_{yy}/a\)
gives
\[
  E^{3/2}\bigl[q_\xi+\partial_\zeta(a_y\mathcal H)\bigr]
  =p_\xi+b p_\zeta+a_y\zeta+a_{yy}Ev_\zeta=\frac{v_\zeta}{a}\mathcal F_g(z)=0.
\]
Differentiating \(F\) with respect to \((v,q)\) and using
\(a_{yy}\mathcal H=-a K_g\mathcal H\) gives \eqref{eq:matrix}.
\end{proof}

\section{One-sided regularity for the Darboux equation}\label{sec:onesided}

\subsection{Weighted estimates for finite differences}\label{sec:weighted}

Let \(A\in C^1\) have the form \eqref{eq:matrix} with \(\mu>0\), and put
\(L=\partial_\xi+A\partial_\zeta\). When \(A=F_W(\xi,\zeta,W(\xi,\zeta))\),
\(A_\zeta\) denotes the total derivative. For a vector field
\(X\in L^2_{\mathrm{loc}}\), interpret
\(A\partial_\zeta X=\partial_\zeta(AX)-A_\zeta X\) in distributions. Write
\(u_+=\max\{u,0\}\), \(\rho=(-\nu)_+\), and for \(h>0\) set
\[
  X^+(\xi,\zeta)=X(\xi,\zeta+h),\qquad \Delta_hX=X^+-X.
\]
Use the same notation for scalars and matrices. Integrals and \(L^2\) norms are with
respect to \(\dd\xi\,\dd\zeta\) unless otherwise indicated.

\begin{lemma}\label{lem:elliptic}
If \(X,LX\in L^2_{\mathrm{loc}}\) on an open set, then
\(\partial_\zeta(\rho^{3/2}X)\in L^2_{\mathrm{loc}}\) and, on each compact subset,
\(\|\rho^{3/2}\Delta_hX\|_2\le Ch\) for all sufficiently small \(h>0\). On
\(\{\nu<0\}\) we have \(X\in H^1_{\mathrm{loc}}\).
\end{lemma}
\begin{proof}
Localize with a smooth cutoff, whose commutator with \(L\) is a bounded multiplier.
First suppose \(X=(u_1,u_2)\) is smooth and compactly supported. Set \(f=LX\),
\(\gamma=\rho^2\). In \(f_1u_{2,\zeta}-f_2u_{1,\zeta}\) the \(b\) terms cancel.
Integrating the remaining Jacobian by parts gives
\[
  \int\gamma(\mu u_{2,\zeta}^2+\rho u_{1,\zeta}^2)
  =\int\gamma(f_1u_{2,\zeta}-f_2u_{1,\zeta})
  +\int u_1(\gamma_\xi u_{2,\zeta}-\gamma_\zeta u_{2,\xi}).
\]
Substitute \(u_{2,\xi}=f_2-bu_{2,\zeta}-\nu u_{1,\zeta}\). Since
\(|D\gamma|\le C\rho\), \(|\nu\gamma_\zeta|\le C\rho^2\) and \(\inf\mu>0\) on the
support, the Cauchy--Schwarz and Young inequalities give
\(\|\rho u_{2,\zeta}\|_2+\|\rho^{3/2}u_{1,\zeta}\|_2\le C(\|X\|_2+\|f\|_2)\).

Let \(J_\epsilon X=j_\epsilon*X\), with \(j_\epsilon\) a standard nonnegative
mollifier supported in \(B(0,\epsilon)\). For a \(C^1\) coefficient \(P\),
integration by parts gives locally
\[
  |[P\partial_i,J_\epsilon]X|\le C\bigl(|x|\,|Dj_\epsilon|+j_\epsilon\bigr)*|X|.
\]
The kernels have uniformly bounded \(L^1\) norms. The commutator tends to zero
locally uniformly on smooth fields, hence strongly in \(L^2_{\mathrm{loc}}\) by
density.

Apply the estimate to \(J_\epsilon X\) and let \(\epsilon\downarrow0\). Since
\(\rho^{3/2}\in C^1\) and \(\rho^{3/2}\le C\rho\), weak compactness gives
\(\partial_\zeta(\rho^{3/2}X)\in L^2_{\mathrm{loc}}\). The Sobolev translation
estimate applied to
\(\rho^{3/2}\Delta_hX=\Delta_h(\rho^{3/2}X)-(\Delta_h\rho^{3/2})X^+\) gives the
difference bound. Where \(\rho>0\), divide locally by the weight and use
\(X_\xi=LX-AX_\zeta\).
\end{proof}

Let \((\xi,\zeta)\mapsto(\xi,\sigma)\) be a \(C^1\) change of coordinates onto
\(\mathcal R=\{|\xi|<2,\,-2<\sigma<B\}\), where \(B>-3/2\). Assume
\(\sigma_\zeta>0\), \(\sigma_\xi+b\sigma_\zeta=0\), \(\nu_\zeta>0\) on \(\{\nu=0\}\)
and \(\nu<0\) on \(\{|\xi|>3/2\}\cup\{\sigma<-3/2\}\). Identify corresponding sets in
both charts, keeping translations in \(\zeta\).
We choose \(\sigma\) so that differentiating a function of \(\sigma\) in the
energy estimate gives a diagonal form. By \eqref{eq:matrix},
\[
  \sigma_\xi J_\times+\sigma_\zeta J_\times A
  =\sigma_\zeta J_\times(A-b\Id)=\sigma_\zeta\diag(\nu,\mu),\qquad
  J_\times=\begin{pmatrix}0&1\\1&0\end{pmatrix}.
\]

For a compact rectangle \(Q\Subset\mathcal R\) choose \(\sup_Q\sigma<\beta<B\) and a
cutoff, smooth in \((\xi,\sigma)\), of the form
\(\chi=\chi_1(\xi)\chi_2(\sigma)\in[0,1]\) with \(\chi|_Q=1\). Let \(\chi_1\) vanish
near \(\xi=\pm2\) with \(\supp\chi_1^\prime\subset\{|\xi|>\nobreak 3/2\}\). Choose \(\chi_2\)
nondecreasing, equal to zero near \(-2\) and to one on
\([\min\{\inf_Q\sigma,-3/2\},B)\), with
\(\supp\chi_2^\prime\Subset(-2,\min\{\inf_Q\sigma,-3/2\})\).
For \(\lambda>0\) put
\[
  d_\beta=(\beta-\sigma)_+,\qquad \phi=\chi d_\beta^{3/2}e^{-\lambda\sigma/2},\qquad K_\phi=\supp\phi.
\]
We use the power \(3/2\) because the negative term from differentiating
\(d_\beta^3\) in \(\phi^2\) is controlled by
\(d_\beta^2\rho\le\epsilon d_\beta^3+C_\epsilon\rho^3\).
Lemma~\ref{lem:elliptic} gives \(\int_{K_\phi}\rho^3|\Delta_hX|^2\le Ch^2\).
We have \(\phi\in C_c^1\), \(\inf_Q\phi>0\) and \(K_\phi\Subset\mathcal R\)
independent of \(\lambda\). Choose \(0<h_0\le1\) so that
\(K_\phi+(\{0\}\times[0,h_0])\) is compactly contained in the \((\xi,\zeta)\) chart.
Take \(h,\eta>0\) for \(w_\eta(h)\) and
\(0<\eta<h_0/4\) for \(I_\eta(X)\).
\[
  \begin{gathered}
  d_h(X)=\|\phi\Delta_h X\|_2,\qquad M_h(X)^2=h^{-1}\int_0^h d_u(X)^2\,\dd u,\\
  w_\eta(h)=\frac{\eta^3}{\sqrt h\,(h+\eta)^{7/2}},\qquad
  I_\eta(X)=\int_0^{h_0}w_\eta(h)d_h(X)^2\,\dd h.
  \end{gathered}
\]

\begin{proposition}\label{prop:energy}
Let \(X,LX\in L^2_{\mathrm{loc}}\) and \(\ell\ge2\). Suppose \(V=\Delta_hX\)
satisfies, in distributions in \((\xi,\zeta,h)\),
\begin{equation}\label{eq:two}
  LV+(\Delta_h A)V_h+\ell A_\zeta V=R_h,
\end{equation}
where \(V_h=\partial_hV\) and \(R_h\) is locally square integrable for \(h>0\). Fix
\(\lambda\) sufficiently large and then \(h_0\) sufficiently small. For
\(0<\eta<h_0/4\), whenever the right-hand side is finite,
\begin{equation}\label{eq:energy}
  I_\eta(X)\le C(h_0)\eta^2+C_1\int_0^{h_0}w_\eta(h)\|\phi R_h\|_2^2\,\dd h.
\end{equation}
The constants are independent of \(\eta\). The first may depend on the local \(L^2\)
norms of \(X,LX\), while \(C_1\) depends only on the coefficients, \(\sigma\), the
cutoff and \(\ell\), and is independent of \(h_0\). In particular,
\(X_\zeta\in L^2(\operatorname{int} Q)\) if for each \(\epsilon>0\) and all sufficiently small \(h>0\)
\begin{equation}\label{eq:absorb}
  \|\phi R_h\|_2\le C_\epsilon h+\epsilon\bigl(d_h(X)+M_h(X)\bigr).
\end{equation}
\end{proposition}
\begin{proof}
Write \(w=w_\eta\). Since \(w(h)=\eta^{-1}w_1(h/\eta)\) and
\(w_1(t)\le\min(t^{-1/2},t^{-4})\), local boundedness of translations in \(L^2\)
gives \(I_\eta(X)<\infty\). Moreover,
\[
  \int_0^\infty h^2w(h)\,\dd h\le C\eta^2,\qquad
  \inf_{[\eta,2\eta]} w\ge c/\eta,\qquad
  -\frac{hw'}w=\frac12+\frac{7h}{2(h+\eta)}.
\]
Set \(m=\phi^2\). By symmetry of \(J_\times A\) and \(J_\times\Delta_h A\),
multiplying \eqref{eq:two} on the left by \(wm V^\top J_\times\) and integrating
by parts gives
\[
\begin{aligned}
  B_\eta'+w\int V^\top T V&=w\int mV^\top J_\times R_h,\qquad
  B_\eta=\tfrac12w\int m V^\top J_\times(\Delta_h A)V,\\
  T&=-\tfrac12(m_\xi J_\times+m_\zeta J_\times A)\\
  &\quad +mJ_\times\bigl[(\ell-\tfrac12)A_\zeta-\tfrac12 A_\zeta^+
  -\tfrac{w'}{2w}\Delta_h A\bigr].
\end{aligned}
\]
Here \(B_\eta^\prime=\partial_h B_\eta\) and \(\partial_h\Delta_h A=A_\zeta^+\). On
compact subintervals of \(0<h<h_0\), mollification in all three variables and the
commutator estimate in the proof of Lemma~\ref{lem:elliptic} justify the identity in
distributions.

Uniform continuity of \(A_\zeta\) and the transport equation
\(\sigma_\xi+b\sigma_\zeta=0\) give, on \(\{m>0\}\), apart from terms containing
derivatives of \(\chi\),
\[
  \frac{T}{m}=\alpha\diag(\nu,\mu)+c_\eta J_\times A_\zeta+o(1),\qquad
  \alpha=\tfrac12(\lambda+3/d_\beta)\sigma_\zeta,\qquad
  c_\eta=\ell-1-\frac{hw'}{2w}\in[1,\ell+1].
\]
The error tends to zero uniformly in \(\eta\) as \(h_0\downarrow0\) since \(|hw'/w|\le4\) and
\(h^{-1}\Delta_h A\to A_\zeta\) uniformly on \(K_\phi\).
Put \(D_\rho=\diag(\nu_+,\mu)+\rho^3\Id\). On \(K_\phi\) there exist
\(\Lambda,c_0>0\) such that
\[
  cJ_\times A_\zeta+\Lambda D_\rho\ge 2c_0\Id,\qquad 1\le c\le\ell+1.
\]
The quadratic form of \(D_\rho\) vanishes on unit vectors only at \(\nu=0\) in
directions \((\pm1,0)\), where the other form equals \(c\nu_\zeta>0\). Compactness
gives the claim.

Fix \(\lambda\) so that \(\lambda\inf_{K_\phi}\sigma_\zeta/2\ge\Lambda\). Since
\(m=\chi^2d_\beta^3e^{-\lambda\sigma}\), Young's inequality gives
\[
  m\alpha\rho\le C_\lambda m^{2/3}\rho\le \tfrac12c_0m+C\rho^3.
\]
As \(\alpha\ge\Lambda\) and \(\nu=\nu_+-\rho\), we have
\[
  m\alpha\diag(\nu,\mu)\ge m\Lambda D_\rho-(m\alpha\rho+m\Lambda\rho^3)\Id.
\]
Terms involving derivatives of \(\chi\) are supported on a compact set where \(\rho\)
is bounded away from zero. Decreasing \(h_0\) to absorb \(o(1)m\) gives
\(T\ge(c_0m-C\mathbf1_{K_\phi}\rho^3)\Id\). By Lemma~\ref{lem:elliptic} the error
integrated against \(|V|^2\) is \(O(h^2)\).

Local \(L^2\) continuity of translations and \(\Delta_h A=O(h)\) give
\(B_\eta(0+)=0\) and \(B_\eta(h_0)=O_{h_0}(\eta^3)\). When the right side of
\eqref{eq:energy} is finite, boundedness of \(T\) and \(w\in L^1\) imply
\(B_\eta^\prime\in L^1\). Integrate in \(h\), use the second moment of \(w\) and
absorb half the positive term by Young's inequality to obtain \eqref{eq:energy}.

Since \(-hw^\prime/w\ge1/2\), we have \(\int_u^{h_0} w(h)\,\dd h/h\le2w(u)\).
Applying Tonelli's theorem to the integral of \(M_h(X)^2\) gives
\(\int_0^{h_0}wM_h(X)^2\,\dd h\le2I_\eta(X)\). In \eqref{eq:absorb} choose
\(\epsilon\) small, then decrease \(h_0\). Absorbing the terms proportional to
\(I_\eta(X)\) in \eqref{eq:energy} gives \(I_\eta(X)=O(\eta^2)\). By \(\inf_Q\phi>0\)
and the lower bound on \(w\), some \(h_\eta\in[\eta,2\eta]\) satisfies
\(\|\Delta_{h_\eta}X/h_\eta\|_{L^2(Q)}\le C\). The quotients converge to \(X_\zeta\)
in distributions. Weak compactness in \(L^2(Q)\) gives the claim.
\end{proof}

\begin{lemma}\label{lem:steklov}
Let \(\phi\ge0\) be bounded on \(\R^2\) with weak derivative satisfying
\(L_\phi=\|\partial_\zeta\phi\|_\infty<\infty\). Define \(d_h,M_h\) using this
weight. If \(f\in L^\infty(\R^2;\R^n)\) has compact support and weak derivative
\(Y=\partial_\zeta f\in L^2\), then for \(h>0\)
\begin{equation}\label{eq:stek}
  \|\phi|\Delta_h f|\,|Y^+|\|_2\le 8\|f\|_\infty\bigl(M_h(Y)+hL_\phi\|Y\|_2\bigr).
\end{equation}
For every \(Y\in L^2(\R^2;\R^n)\) and \(h>0\), the Steklov average
\(B_h=T_hY=h^{-1}\int_0^hY(\xi,\zeta+u)\,\dd u\) satisfies
\begin{equation}\label{eq:endpoints}
  \|\phi(Y^+-B_h)\|_2\le M_h(Y)+hL_\phi\|Y\|_2,\qquad
  d_h(Y)\le2M_h(Y)+hL_\phi\|Y\|_2.
\end{equation}
\end{lemma}
\begin{proof}
We first prove \eqref{eq:endpoints}. Jensen's inequality gives
\(\|\phi(B_h-Y)\|_2\le M_h(Y)\). For \(0\le u<h\), translation gives
\[
  \|\phi(Y^+-Y(\xi,\zeta+u))\|_2\le d_{h-u}(Y)+2uL_\phi\|Y\|_2.
\]
Averaging in \(u\) gives the first bound, and the triangle inequality gives the second.

For \eqref{eq:stek}, take \(Y=\partial_\zeta f\). Since \(B_h=(T_hf)_\zeta=\Delta_h f/h\)
and \(h(B_h)_\zeta=\Delta_hY\), we have
\(B_h\in L^\infty\cap L^2_\xi H^1_\zeta\). Put \(N_h=\|\phi|B_h|^2\|_2\). Take the
inner product of \(B_h=(T_hf)_\zeta\) with \(\phi^2|B_h|^2B_h\) and integrate by
parts in \(\zeta\) for almost every \(\xi\). Using
\(|\partial_\zeta(|B_h|^2B_h)|\le3|B_h|^2|(B_h)_\zeta|\) gives
\[
  hN_h^2\le \|f\|_\infty N_h\bigl(2hL_\phi\|Y\|_2+3d_h(Y)\bigr).
\]
By \(Y^+=B_h+(Y^+-B_h)\) the left side of \eqref{eq:stek} is at most
\(hN_h+2\|f\|_\infty\|\phi(Y^+-B_h)\|_2\). The last estimate and \eqref{eq:endpoints}
give \eqref{eq:stek}.
\end{proof}

\subsection{Regularity after the partial Legendre transform}

\begin{theorem}\label{th:onesided}
Let \(W\in C^1\) be as in Lemma~\ref{lem:flux} and satisfy \eqref{eq:flux}. Suppose
\(F\) is smooth in the independent variables \((\xi,\zeta,v,q)\) near the graph of
\(W\) over every compact subset of the coordinate domain. Under the hypotheses on
\(A\) and \(\sigma\) in Section~\ref{sec:weighted}, \(W\) is smooth and \(z\) is
smooth in the corresponding semigeodesic coordinates. On \(\{\nu<0\}\) the same
conclusion holds locally without the coordinate hypotheses of
Section~\ref{sec:weighted}.
\end{theorem}
\begin{proof}
For \(X,LX\in L^2_{\mathrm{loc}}\) we have in \((\xi,\zeta,h)\) the distributional
identity
\begin{equation}\label{eq:endpointidentity}
  \Delta_h(LX)=L(\Delta_hX)+(\Delta_h A)\partial_h(\Delta_hX).
\end{equation}
For smooth \(X\) this follows from \(\partial_h(\Delta_h X)=(X_\zeta)^+\). Pass to
the limit by mollification as in Lemma~\ref{lem:elliptic}, interpreting the last term
as \(\partial_h[(\Delta_hA)\Delta_hX]-A_\zeta^+\Delta_hX\).

\textbf{First derivatives.} Put \(Z=W_\zeta\), \(X_k=\partial_\zeta^k W\),
\(e_Z=(1,Z)\). Let \(\dd^jF\) denote the \(j\)-th differential in \((\zeta,W)\) at
fixed \(\xi\). Powers in the argument list indicate repetition. Differentiating
\eqref{eq:flux} gives \(LZ=G_1=-\dd^2 F[e_Z^2]\). Regarding \(G_1\) as a function of
\((\xi,\zeta,W,Z)\), we have
\(D_ZG_1[\eta_0]=-2\dd^2F[e_Z,(0,\eta_0)]=-2A_\zeta\eta_0\). Since the increment of
\((\zeta,W)\) is \(O(h)\), taking \(X=Z\) in \eqref{eq:endpointidentity} and
expanding \(G_1\) in \(Z\) gives \eqref{eq:two} with \(\ell=2\) and
\(|R_h|\le C(h+|\Delta_hZ|^2)\). Uniform continuity of \(Z\) gives
\(\|\phi R_h\|_2\le Ch+o(1)d_h(Z)\), hence \eqref{eq:absorb}.
Proposition~\ref{prop:energy} yields \(Z_\zeta\in L^2_{\mathrm{loc}}\) and the
equation gives \(Z\in H^1_{\mathrm{loc}}\).

\textbf{Differentiated equations.} Let \(k\ge2\) and assume
\(X_j\in H^1_{\mathrm{loc}}\) for \(1\le j<k\). Then \(X_k\in L^2_{\mathrm{loc}}\).
Differentiation and \eqref{eq:endpointidentity} give
\begin{align}
  LX_k+(k+1)A_\zeta X_k&=G_k,\qquad G_2=-\dd^3 F[e_Z^3],\label{eq:deriv}\\
  R_h&=\Delta_hG_k-(k+1)(\Delta_h A_\zeta)X_k^+.\label{eq:source}
\end{align}
Here \eqref{eq:source} is the right side of \eqref{eq:two} for \(X=X_k\) and
\(\ell=k+1\). For \(k=2\), use \(\partial_\zeta G_1=G_2-2A_\zeta X_2\). For higher
orders,
\[
  G_k=\partial_\zeta G_{k-1}-k(\partial_\zeta A_\zeta)X_{k-1},\qquad k\ge3.
\]
Thus \(G_k\) is polynomial in \(X_1,\ldots,X_{k-1}\) with smooth coefficients in
\((\xi,\zeta,W)\) and total derivative order at most \(k+1\) per monomial. The
two-dimensional Sobolev embedding \(H^1_{\mathrm{loc}}\subset L^r_{\mathrm{loc}}\)
for \(2\le r<\infty\) and H\"older's inequality give
\(G_k,LX_k\in L^2_{\mathrm{loc}}\). The product rules follow by local \(H^1\)
approximation. In particular, \(A_\zeta\) is continuous, and for \(k\ge3\) the bound
\(|\partial_\zeta A_\zeta|\le C(1+|X_2|)\) gives
\((\partial_\zeta A_\zeta)X_{k-1}\in L^2_{\mathrm{loc}}\).

For norms on \(\R^2\), multiply by a smooth, compactly supported cutoff equal to one
near \(K_\phi+(\{0\}\times[0,h_0])\) and extend by zero. Since
\(A_\zeta=\dd(F_W)[e_Z]\), we have \(|\Delta_h A_\zeta|\le C(h+|\Delta_h Z|)\).

\textbf{Second derivatives.} For \(k=2\), \(Z\in C^0\cap H^1_{\mathrm{loc}}\) gives
\(G_2\in H^1_{\mathrm{loc}}\). Thus in \eqref{eq:source} it remains to estimate
\(|\Delta_hZ|\,|X_2^+|\). Write the localized \(Z\) as \(\psi+f\), with \(\psi\) a
mollification and \(\|f\|_\infty\le\delta\). On \(K_\phi\),
\[
  |\Delta_hZ|\,|X_2^+|\le|\Delta_h\psi|\,|X_2^+|+|\Delta_h f|\,|\psi_\zeta^+|+|\Delta_h f|\,|f_\zeta^+|.
\]
The first two weighted \(L^2\) norms are \(O_\psi(h)\) since
\(\|\Delta_h\psi\|_\infty\le h\|\psi_\zeta\|_\infty\) and
\(\|\Delta_h f\|_2\le h\|f_\zeta\|_2\). By \(M_h(f_\zeta)\le M_h(X_2)+O_\psi(h)\) and
Lemma~\ref{lem:steklov}, the last weighted norm is at most
\(8\delta M_h(X_2)+O_\psi(h)\). Taking \(\delta\) small gives \eqref{eq:absorb}.

\textbf{Higher derivatives.} For \(k\ge3\) we can use \(Y=X_2\in H^1_{\mathrm{loc}}\).
Put \(X=X_k\). In \(\Delta_hG_k\)
the coefficient differences are \(O(h)\). For \(1\le j\le k-2\),
\(\Delta_hX_j=hT_hX_{j+1}\), so the corresponding products are \(O(h)\) in \(L^2\)
by the same Sobolev and H\"older estimates. If the difference falls on \(X_{k-1}\),
the remaining factors have total order at most two and their product is bounded
by \(C(1+|Y|+|Y^+|)\).

Put \(B_h=T_hX\) and \(f_h=\phi B_h\), so \(hf_h=\phi\Delta_h X_{k-1}\).
In the second term of \eqref{eq:source} write \(X^+=B_h+(X^+-B_h)\).
Since \(\Delta_hZ=hT_hY\) on \(K_\phi\) and \(\|\Delta_hZ\|_\infty=o(1)\), we have
\[
  \phi|\Delta_h Z|\,|B_h|=|T_hY|\,|hf_h|,\qquad
  \|\phi\,|\Delta_h Z|\,(X^+-B_h)\|_2\le o(1)M_h(X)+O(h)
\]
by \eqref{eq:endpoints} applied to \(X\in L^2\).
We have \(Y\in H^1_\xi L^2_\zeta\subset L^\infty_\xi L^2_\zeta\).
Hence \(P_h=|Y|+|Y^+|+|T_hY|\) is uniformly bounded in \(L^\infty_\xi L^2_\zeta\), and
\[
\begin{aligned}
  \|\phi R_h\|_2
  &\le Ch+C\|P_h\,h f_h\|_2+o(1)M_h(X)\\
  &\le Ch+C\|P_h\|_{L^\infty_\xi L^2_\zeta}\|hf_h\|_{L^2_\xi L^\infty_\zeta}
       +o(1)M_h(X).
\end{aligned}
\]
Since \(\|hf_h\|_2\le Ch\) and
\(\partial_\zeta(hf_h)=\phi_\zeta\Delta_h X_{k-1}+\phi\Delta_h X\),
integrating \(\partial_\zeta|hf_h|^2\) in \(\zeta\) and using Cauchy--Schwarz gives
\[
  \|hf_h\|_{L^2_\xi L^\infty_\zeta}^2
  \le 2\|hf_h\|_2\|\partial_\zeta(hf_h)\|_2\le Ch\bigl(h+d_h(X)\bigr).
\]
Young's inequality now gives \eqref{eq:absorb}.
Thus for all \(k\ge2\), Proposition~\ref{prop:energy} and \eqref{eq:deriv} give
\(X_k\in H^1_{\mathrm{loc}}\), closing the induction.

On \(\{\nu<0\}\), apply Lemma~\ref{lem:elliptic} successively to \(Z\) and each
\(X_k\) in \eqref{eq:deriv}, using the same product bounds.

In either case, for every \(j\) we have locally
\(W\in H^1_\xi H^j_\zeta\subset C^0_\xi H^j_\zeta\), so all \(\zeta\) derivatives are
jointly continuous. The equation \(W_\xi=-AW_\zeta-(\partial_\zeta F)(\xi,\zeta,W)\)
gives all mixed derivatives by induction on the number of \(\xi\) derivatives, with
\(\partial_\zeta F\) taken at fixed state. Since \(v_\zeta=1/H_{yy}>0\), the inverse
is smooth. The identities \(z_y=\zeta\) and \(z_\xi=F_1(\xi,\zeta,W)\), in the
inverse coordinates, yield smoothness of \(z\).
\end{proof}

\subsection{Metrics whose Gaussian curvature vanishes on a circle}\label{sec:charts}

By Lemma~\ref{lem:flux}, \(v_\xi+bv_\zeta=-H_{\xi y}/H_{yy}\).
Thus in semigeodesic coordinates the field \(\partial_\xi+b\partial_\zeta\) becomes
\begin{equation}\label{eq:tangent}
  T=\partial_\xi-\frac{H_{\xi y}}{H_{yy}}\partial_y,\qquad H(T,\partial_y)=0.
\end{equation}
Take \(\sigma\) constant along the flow of \(\partial_\xi+b\partial_\zeta\).
The derivative of the flow with respect to its initial value is positive, so
\(\sigma_\zeta>0\) at \(\xi=0\) implies \(\sigma_\zeta>0\) along the flow.

Put \(P_\circ(X,Y)=X^2+Y^2-1\). For \(\kappa>0\), solve near \(S^+\)
\begin{equation}\label{eq:base}
  \partial_{YY}a_\kappa=-\kappa P_\circ a_\kappa,\qquad a_\kappa(X,0)=1,\qquad \partial_Ya_\kappa(X,0)=0.
\end{equation}
Smooth dependence on parameters in \eqref{eq:base} gives \(a_\kappa\to1\) in every
\(C^k(S^+)\) as \(\kappa\downarrow0\). For small \(\kappa>0\),
\(g_\kappa=a_\kappa^2\dd X^2+\dd Y^2\) is positive definite with curvature
\(\kappa P_\circ\).

\begin{theorem}\label{th:circle}
There exist \(\omega\in(0,1/200)\) and \(\delta_\circ>0\) with the following
properties. Suppose \(g\in C^2(D)\), \(\|g-\Eu\|_{C^2(D)}<\delta_\circ\) and, for
some \(\kappa>0\),
\[
  K_g=\kappa P_\circ\ \text{on }D\setminus S_0,\qquad K_g<0\ \text{on }S_0.
\]
Let \(z\in C^2(D^\circ)\) solve \(\mathcal F_g(z)=0\) on \(D^\circ\) and satisfy
\eqref{eq:cone} there with this \(\omega\) and \(H_{YY}>0\).
\begin{enumerate}[label=\textup{(\roman*)},leftmargin=2.1em]
\item\label{it:smooth} Suppose that on an open neighborhood of \(D\), \(g\) is smooth
and \(z\in C^2\) satisfies \(\mathcal F_g(z)=0\). If \(K_g>0\) and \(E>0\) on \(\partial D\), then \(z\) is
smooth near \(D\).
\item\label{it:rough} Let \(m\ge8\) be an integer. Suppose \(g\in C^{m-1,1}(D)\) is
smooth off \(o\) and \(z\in C^4(D)\). Then near \(o\) there are \(C^1\) functions
\(\ell_{\mathrm{lo}},\ell_{\mathrm{up}}\) vanishing at \(o\) such that \(z\) is
smooth where \(\ell_{\mathrm{lo}}<0\) and where \(\ell_{\mathrm{up}}>0\). For each of
these functions,
\[
  \dd\ell(o)=k_\ell(\dd Y-m_\ell\dd X),\qquad k_\ell>0,\qquad H(o)((1,m_\ell),(1,m_\ell))<0.
\]
\end{enumerate}
\end{theorem}
\begin{proof}
Vertical lines are tangent to the unit circle at \((\pm1,0)\). To obtain
\(\nu_\zeta>0\) there as well, we start the normal geodesics on a parabola.
Let \(\Psi(\xi,y)=(X,Y)\) be the point at signed arclength \(y+2\) on the upward
unit-speed geodesic normal to the curve \((\xi,-2+\epsilon\xi^2/2)\) at parameter
\(\xi\). Dots denote \(\partial_y\). For the Euclidean metric,
\[
  (\dot X,\dot Y)=\frac{(-\epsilon\xi,1)}{\sqrt{1+\epsilon^2\xi^2}},\qquad X=\xi+(y+2)\dot X.
\]
Choose \(\epsilon>0\) so small that on a neighborhood of \([-2.3,2.3]^2\) we have
\(\|\Psi-\Id\|_{C^1}<5\cdot10^{-4}\) and for \(\xi\ne0\) also \(X\xi>0\). Thus on the
lower unit semicircle \(X\dot X+Y\dot Y<0\), including both endpoints. By compactness
this inequality persists on the arc \(X^2+Y^2=1,\ Y\le4d_*\) for some \(0<d_*<1/20\).

Geodesics and their first variations depend continuously on the metric in \(C^2(D)\),
and the Euclidean segments lie in \(D^\circ\). Choose \(\delta_\circ\) small to
preserve the strict inequality on this arc and ensure \(\|\Psi-\Id\|_{C^1}<10^{-3}\),
both for \(g\) and for its pullback under \((X,Y)\mapsto(X,-Y)\). This bound implies
injectivity. For \(p\in[-2.2,2.2]^2\), \(u\mapsto p+u-\Psi(u)\) is a contraction of
\([-2.3,2.3]^2\) into itself, so \(p\) lies in the image. Since \(g_{yy}=1\) and
\(\partial_yg_{\xi y}=\tfrac12\partial_\xi g_{yy}\), initial orthogonality gives
\(g=a^2\dd\xi^2+\dd y^2\). Fix \(0<\omega<\min\{1/200,d_*/24\}\). These choices are
independent of \(\kappa,z\).

Put \(n=(n_1,n_2)=(\dot X,\dot Y)\). By \(|n_1|,|n_2-1|<10^{-3}\) and
\eqref{eq:cone}, \(H_{yy}/H_{YY}\ge n_2^2-\omega(n_1^2+2|n_1n_2|)>0\). Also
\(H_{XY}n_1+H_{YY}n_2\ge H_{YY}(n_2-\omega|n_1|)>0\). Since \(z_{yy}=H_{yy}>0\),
\(y\mapsto z_y\) is strictly increasing. In both cases, \(a\) is at least \(C^2\),
so \(b=a_yp\) is \(C^1\) in \((\xi,\zeta)\). We use the flow in these coordinates.
Prescribe \(\sigma=Y\) at \(\xi=0\), where
\(\sigma_\zeta=\dot Yv_\zeta>0\). Write \(T=T_X\partial_X+T_Y\partial_Y\).
By \eqref{eq:tangent}, \(T_Y=m_\sigma T_X\), where
\begin{equation}\label{eq:labelslope}
  m_\sigma=-\frac{H_{XX}n_1+H_{XY}n_2}{H_{XY}n_1+H_{YY}n_2},\qquad
  |m_\sigma|\le\omega\frac{\max(|n_1|,|n_2|)}{n_2-\omega|n_1|}<2\omega.
\end{equation}
Since \(T_X(n_2-m_\sigma n_1)=\det D\Psi>0\), we have \(T_X>0\). For \(|\xi|\le2\)
the horizontal displacement from \(\xi=0\) is less than \(3\), so
\(|Y-\sigma|\le6\omega<d_*/4\). For \(|\sigma|\le2\) we have
\(|y|\le 2+6\omega+10^{-3}<2.3\), so the flow extends to \(\xi=\pm2\). Since
\(\sigma_\zeta>0\), this gives coordinates on \(\{|\xi|<2,\ |\sigma|<2\}\).

For \(|\xi|<2\) and \(-2<\sigma<2d_*\) we have \(Y<3d_*\). At every curvature zero in
this region, since \(K_g=\kappa P_\circ\) near the unit circle, \eqref{eq:matrix}
gives
\begin{equation}\label{eq:crossing}
  \partial_y(K_g\circ\Psi)=2\kappa(X\dot X+Y\dot Y)<0,\qquad
  \nu_\zeta=-a\mathcal H\,\partial_y(K_g\circ\Psi)\,v_\zeta>0.
\end{equation}
For \(|\xi|>3/2\) or \(\sigma<-3/2\) we have \(|X|>1.499\) or \(Y<-1.48\),
respectively, hence \(K_g>0\) and \(\nu<0\). At \(\xi=\pm2\) we have \(|X|>1.9\), so
each level curve is a graph over \(|X|\le1.1\). By \(|Y-\sigma|\le6\omega\) the upper
and lower edges lie above \(Y=d_*\) and below \(Y=-1.1\), respectively. By continuous
dependence and uniqueness, the graphs with \(-2<\sigma<2d_*\) cover
\([-1.1,1.1]\times[-1.1,d_*]\).

\textbf{Case~\ref{it:smooth}.} Apply Theorem~\ref{th:onesided} on
\(\{|\xi|<2,\,-2<\sigma<2d_*\}\) using \eqref{eq:crossing} and the preceding sign
conditions. Repeating the argument after reflection across \(Y=0\) gives smoothness
of \(z\) near \([-1.1,1.1]^2\). Elsewhere in \(D\) we have
\(K_g\ge\kappa(1.1^2-1)>0\). By hypothesis and continuity, \(K_g,E>0\) also near
\(\partial D\). In these regions \(\det H=K_g\det(g_{ij})E>0\). Choose the sign of
\(z\) locally so that \(H_{yy}>0\) in semigeodesic coordinates and apply the elliptic
case of Theorem~\ref{th:onesided}.

\textbf{Case~\ref{it:rough}.} Write \(o=\Psi(\xi_o,y_o)\),
\(\widehat\sigma(\xi,y)=\sigma(\xi,z_y(\xi,y))\) and
\(\sigma_o=\widehat\sigma(\xi_o,y_o)\). Since \(g\in C^{m-1,1}\), the geodesic flow
and \(\Psi\) are of class \(C^{m-2}\), so the matrix \(A\) in \eqref{eq:matrix} and
\(\widehat\sigma\) are \(C^1\). Also \(\widehat\sigma_y=\sigma_\zeta H_{yy}>0\) and
\(|\sigma_o|<d_*/4\).

Restrict the lower region to \(\sigma<\sigma_o\). Since \(\widehat\sigma_y>0\), the
corresponding region in semigeodesic coordinates avoids the ray
\(\xi=\xi_o,\ y\ge y_o\). Since \(y_o>-2\) and \(\Psi\) is injective, every geodesic
segment from the initial curve to this region avoids \(o\). Over any compact subset
the union of these segments is compact. Smooth dependence for the geodesic equation
makes \(\Psi,a\) smooth nearby and the flux \(F\) smooth in its independent arguments
near the corresponding graph. The hypotheses of Section~\ref{sec:weighted} persist
with \(B=\sigma_o>-3/2\). Theorem~\ref{th:onesided} and the smooth coordinate change
give smoothness of \(z\) on this open side.

Set \(\ell_{\mathrm{lo}}=(\widehat\sigma-\sigma_o)\circ\Psi^{-1}\). For
\(R(X,Y)=(X,-Y)\), let \(\widetilde\ell_{\mathrm{lo}}\) be the corresponding function
for \(R^*g,z\circ R\). Put
\(\ell_{\mathrm{up}}=-\widetilde\ell_{\mathrm{lo}}\circ R\). By
\eqref{eq:labelslope}, at \(o\) the level curve in the lower chart has slope
\(m_\ell\) and \(k_\ell=\widehat\sigma_y/(n_2-m_\ell n_1)>0\). The minus sign ensures
\(k_\ell>0\) also for \(\ell_{\mathrm{up}}\).

In either chart at \(o\), \eqref{eq:tangent}, \(K_g<0\) and \(E>0\) give
\(T_X^2 H((1,m_\ell),(1,m_\ell))=H(T,T)=H_{\xi\xi}-H_{\xi y}^2/H_{yy}<0\).
\end{proof}

\section{A conformal perturbation in a wedge}\label{sec:wedge}

In the coordinates \((X,Y)\), write \(H(o)=(h_{ij})\). Suppose \(h_{22}>0\) and
\(\det H(o)<0\). The principal part of the linearization of \eqref{eq:darboux} is
\(\cof(H):D^2\). Since \(\cof(H)((-m,1),(-m,1))=H((1,m),(1,m))\), the characteristic
slopes at the origin are
\[
  m_\pm=\frac{-h_{12}\pm\sqrt{h_{12}^2-h_{11}h_{22}}}{h_{22}}.
\]
For \(m_-<\beta<m_+\) set \(t_\beta=Y-\beta X\), \(s=X\). The Jacobian determinant of
\((X,Y)\mapsto(t_\beta,s)\) is \(-1\) and the characteristic speeds
\(\dd s/\dd t_\beta\) at the origin are
\begin{equation}\label{eq:speeds}
  c_-=(m_--\beta)^{-1}<0,\qquad c_+=(m_+-\beta)^{-1}>0.
\end{equation}
In this section \(A=(A^{ij})\) denotes a symmetric \(C^1\) matrix in \((t,s)\)
coordinates with \(A^{tt}\ne0\) and \(\det A<0\). Let \(\gamma_-<\gamma_+\) be the
roots of \(A^{tt}c^2-2A^{ts}c+A^{ss}=0\), and put
\(D_\pm=\partial_t+\gamma_\pm\partial_s\). Then
\[
  D_\pm D_\mp v=\frac{A:D^2v}{A^{tt}}+(D_\pm\gamma_\mp)v_s,\qquad
  v_s=\frac{D_+v-D_-v}{\gamma_+-\gamma_-}.
\]

\subsection{Propagation of regularity up to noncharacteristic lines}

\begin{lemma}\label{lem:propagate}
Under the hypotheses of Theorem~\ref{th:circle}\,\ref{it:rough}, fix
\(m_-<\beta_-<\beta_+<m_+\). Suppose that near \(o\) the metric \(g\) agrees on both
\(t_{\beta_-}\le0\) and \(t_{\beta_+}\ge0\) with a smooth metric \(\bar g\). Then
near \(o\) all derivatives of \(z\) through order \(m\) extend continuously to each
line from the indicated side.
\end{lemma}
\begin{proof}
On the lower side set \(\ell=\ell_{\mathrm{lo}}\), \(\beta=\beta_-\) and
\(t=t_\beta\). Theorem~\ref{th:circle}\,\ref{it:rough} gives \(m_-<m_\ell<m_+\), so
by \eqref{eq:speeds}
\[
  \dd\ell(o)(\partial_t+c_\pm\partial_s)=k_\ell\frac{m_\pm-m_\ell}{m_\pm-\beta}>0.
\]
The map \(c\mapsto\dd\ell(o)(\partial_t+c\partial_s)\) is affine, hence positive on
\([c_--2\rho_0,c_++2\rho_0]\) for small \(\rho_0>0\). For small \(e>0\), consider the
trapezoid \(s\in I(t)\) with
\begin{equation}\label{eq:trapezoid}
  I(t)=[-\rho_0e+(c_++\rho_0)t,\ \rho_0e+(c_--\rho_0)t],\qquad -e\le t\le0.
\end{equation}
At \(t=-e\) the base consists of the points \((-e,-ec)\) with
\(c\in[c_--2\rho_0,c_++2\rho_0]\). Taylor's formula gives \(\ell(-e,-ec)<0\)
uniformly, so \(z\) is smooth near the base. In \((t,s)\) coordinates, for \(A=\cof(H)\) we have
\(A^{tt}(o)=H_{ss}(o)=h_{22}(\beta-m_-)(\beta-m_+)<0\). By continuity, \(H_{ss}<0\)
and \(c_--\rho_0<\gamma_-<\gamma_+<c_++\rho_0\) on \eqref{eq:trapezoid}, so backward
characteristics reach the base inside the trapezoid.

Assume \(z\in C^j\) on the closed trapezoid, \(4\le j<m\), and put
\(u=(D^\alpha z)_{|\alpha|=j-1}\). Since \(g=\bar g\) on this side, apply each
derivative of order \(j-1\) to \(\mathcal F_{\bar g}(z)=0\),
taking the final derivative in distributions. This gives
\[
  A:D^2u=\mathcal B^i\partial_i u+f,\qquad \mathcal B^i,f\in C^1.
\]
The principal part acts componentwise. Since \(2(j-2)>j-1\), each remaining term
contains at most one derivative of order \(j\), a component of \(Du\). All other
factors are \(C^1\).

Set \(U_\pm=D_\pm u\) and \(U=(U_-,U_+)\). Since \(\gamma_\pm\in C^2\) are uniformly
separated, factorization gives \(D_\mp U_\pm=C_\pm U+f/A^{tt}\) with
\(C_\pm\in C^1\). By the kernel estimate in the proof of Lemma~\ref{lem:elliptic} and
uniform approximation, mollifier commutators on continuous fields converge locally
uniformly to zero. Integrate the mollified equations along characteristics, pass to
the limit and extend to the boundary by continuity.

On a time interval \([a,a+h]\subset[-e,0]\), let \(s_\mp(\tau;t,s)\) solve
\(\dot s_\mp=\gamma_\mp(\tau,s_\mp)\) with \(s_\mp(t;t,s)=s\). The linear part
of the integral equation is
\[
  (\mathcal K V)_\pm(t,s)=\int_a^t(C_\pm V)(\tau,s_\mp(\tau;t,s))\,\dd\tau .
\]
On the part of the trapezoid with \(a\le t\le a+h\), write
\(\|V\|_{C_t^0C_s^1}=\|V\|_\infty+\|\partial_s V\|_\infty\) for \(V,\partial_s V\)
continuous. The variational equation gives
\(|\partial_s s_\mp|\le\exp(h\|\partial_s\gamma_\mp\|_\infty)\).
Differentiating the integral in \(s\) gives
\(\|\mathcal K V\|_{C_t^0C_s^1}\le Ch\|V\|_{C_t^0C_s^1}\), with \(C\)
independent of the interval. The same estimate holds in \(C^0\).
The initial values and the integral of \(f/A^{tt}\) along the characteristics
give a \(C_t^0C_s^1\) inhomogeneous term for \(C^1\) data at \(t=a\).
Starting from the smooth base data, solve by contraction on successive short
intervals in \(C_t^0C_s^1\). Uniqueness in \(C^0\) identifies the solution
with \(U\). The transport equations give continuity of \(U_t\), hence
\(Du\in C^1\) and \(z\in C^{j+1}\).

Induction from \(j=4\) gives \(z\in C^m\) up to \(I(0)\), which contains \(0\)
in its interior. For the upper side take \(\beta=\beta_+\), \(t=-t_\beta\) and
\(\ell=-\ell_{\mathrm{up}}\). The speeds in \eqref{eq:speeds} change sign and
reverse order, so both directional derivatives remain positive.
\end{proof}

\subsection{Integration along a straight characteristic}

Set \(t=Y-\beta_-X\), \(s=X\) and \(\delta=\beta_+-\beta_->0\). The bounding lines
are \(t=0\) and \(t=\delta s\). Choose \(0\le\psi\in C_c^\infty((0,\delta))\),
\(\psi\not\equiv0\), and extend it by zero. For an integer \(m\ge4\) put
\begin{equation}\label{eq:wedge}
  \Phi(t,s)=\begin{cases}
  s^m\psi(t/s),&s>0,\\
  0,&s\le0,
  \end{cases}
  \qquad \Gamma=\{s\ge0,\ 0\le t\le\delta s\}.
\end{equation}
Write \(x=(t,s)\). Homogeneity and smoothness on the unit circle give
\(|D^j\Phi(x)|\le C_j|x|^{m-j}\) for \(x\ne o\). Derivatives through order \(m-1\)
extend by zero at \(o\). Integrating the bounded derivatives of order \(m\) along
segments, splitting at \(o\) if necessary, gives
\(\Phi\in C^{m-1,1}_{\mathrm{loc}}\).

\begin{lemma}\label{lem:moment}
Let \(\mathcal P(D)\) and \(\mathcal Q(D)\) be homogeneous second-order differential
operators with constant coefficients. We write their symbols using
\(\partial_i\mapsto\theta_i\). Suppose \(\mathcal P(D)\) is strictly hyperbolic in
\(t\), with characteristic speeds \(c_-<c_+\) satisfying \(1-\delta c_\pm>0\), and
\(\mathcal Q\) is positive definite. Set \(c=c_+\) and
\(I_c=\int_0^\delta\psi(\theta)(1-c\theta)^{-m-2}\,\dd\theta\). For \(r>0\),
\begin{equation}\label{eq:moment}
  \int_{\R}(\mathcal Q(D)\Phi)(t,r+ct)\,\dd t=m(m+1)\mathcal Q(-c,1)I_c\,r^{m-1}>0.
\end{equation}
Consequently, for \(b_0\ne0\) the equation \(\mathcal P(D)U=b_0\mathcal Q(D)\Phi\)
has no distributional solution supported in \(\Gamma\).
\end{lemma}
\begin{proof}
Use coordinates \((t,r)\) with \(r=s-ct\). At fixed \(r>0\) the slice of \(\Gamma\)
is \(0\le t\le\delta r/(1-\delta c)\). Substitution of \(\theta=t/(r+ct)\) gives
\(\int_{\R}\Phi(t,r+ct)\,\dd t=I_c r^{m+1}\) with \(I_c>0\).

The original derivatives become \(\partial_t-c\partial_r,\partial_r\). Integration in
\(t\) leaves only \(\mathcal Q(-c,1)\partial_r^2\), proving \eqref{eq:moment}. If
\(U\) is a distribution supported in \(\Gamma\), restrict \(r\) to a compact
subinterval of \((0,\infty)\) and insert a smooth compactly supported cutoff in \(t\)
equal to one near the corresponding slices. Since \(\mathcal P(-c,1)=0\), the left
side integrates to zero, contradicting \eqref{eq:moment}.
\end{proof}

\subsection{Incompatibility of the one-sided Taylor expansions}

\begin{proposition}\label{prop:jets}
Let \(m\ge8\) be an integer and \(\bar g\) a smooth metric near \(o\). Choose a
smooth cutoff \(\chi_0\) equal to one near \(o\) and set \(h=\chi_0\Phi\),
\(g=e^{2\varepsilon h}\bar g\), \(\varepsilon\ne0\). Suppose \(z\in C^3\) solves
\(\mathcal F_g(z)=0\), with \(K_g(o)<0\) and \(E(o)>0\). In \((t,s)\) coordinates
assume \(\mathcal P(D)=\cof(\nabla_g^2z)(o):D^2\) is strictly hyperbolic in \(t\)
with characteristic speeds \(c_-<c_+\) satisfying \(1-\delta c_\pm>0\). Then \(z\)
cannot be \(C^m\) up to the boundary on both \(t\le0\) and \(t\ge\delta s\) in any
neighborhood of \(o\).
\end{proposition}
\begin{proof}
Suppose otherwise. The derivatives of \(z\) through order \(m\) agree on the
overlap \(\{s<0,\ \delta s<t<0\}\), so their one-sided limits at \(o\) coincide.
Denote the common Taylor polynomial by \(J_m\). For
\(w=z-J_m\), Taylor's formula along rays gives uniformly on both sides
\begin{equation}\label{eq:taylor}
  D^\alpha w(x)=o(|x|^{m-|\alpha|}),\qquad |\alpha|\le1.
\end{equation}
By \eqref{eq:wedge}, \(h\in C^{m-1,1}\) and \(g=\bar g\) on both sides.
Differentiating \(\mathcal F_{\bar g}(z)=0\) on \(t<0\) and passing to \(o\) gives
\(D^\alpha\mathcal F_{\bar g}(J_m)(o)=0\) for \(|\alpha|\le m-2\). Hence
\(\mathcal F_{\bar g}(J_m)=O(|x|^{m-1})\) in a full neighborhood.

Since \(\mathcal F_g\) is quadratic in the first and second derivatives,
linearization at \(z_*=(z+J_m)/2\) gives the identity
\begin{equation}\label{eq:linear}
  A^{ij}w_{ij}+B^i w_i=-\mathcal F_g(J_m),
\end{equation}
where \(A=\cof(\nabla_g^2z_*)\) and
\(B^k=-A^{ij}\Gamma^k_{ij}+2K_g\det(g)g^{ki}\partial_i z_*\). Thus \(A\in C^1\),
\(B\) is continuous and \(A(o):D^2=\mathcal P(D)\).

By the conformal curvature formula the curvature term in \(-\mathcal F_g(J_m)\) is
\[
  \det(\bar g)(K_{\bar g}-\varepsilon\Delta_{\bar g}h)(e^{2\varepsilon h}-|\dd J_m|_{\bar g}^2).
\]
The difference of the two connections and the first-order part of
\(\Delta_{\bar g}h\) are \(O(|Dh|)=O(|x|^{m-1})\). Near \(o\) we have \(h=\Phi\) and
\(e^{2\varepsilon h}-1=O(|x|^m)\). Since \(D^2\Phi=O(|x|^{m-2})\), evaluating the
coefficients of \(D^2\Phi\) at the origin introduces an error of \(O(|x|^{m-1})\).
Thus
\begin{equation}\label{eq:forcing}
  \begin{gathered}
  -\mathcal F_g(J_m)=b_0\mathcal Q(D)\Phi+O(|x|^{m-1}),\\
  \mathcal Q(D)=\bar g^{ij}(o)\partial_{ij},\qquad b_0=-\varepsilon\det(\bar g(o))E(o)\ne0.
  \end{gathered}
\end{equation}
Use the fields \(D_\pm\) associated with \(A\) in \eqref{eq:linear} and set
\(f=\mathcal Q(D)\Phi\). By strict hyperbolicity, \(A^{tt}\) stays nonzero and
\(\gamma_+-\gamma_-\) stays positive near \(o\). Since \(A\in C^1\) and
\(f=O(|x|^{m-2})\), the factorization and \eqref{eq:forcing} give
\[
  D_\pm D_\mp w=\frac{b_0}{A^{tt}(o)}f+O(|x|^{m-1}+|Dw|).
\]
Choose \(M>\max_\pm\|\gamma_\pm\|_\infty\) near the origin. For small \(a>0\) put
\(N(a)=\sup_{t\ge0,\ |s|+Mt\le a}|Dw|\). Both families of backward characteristics
reach \(t=0\) within this triangle. Since \(|Dw|\le C(|D_+w|+|D_-w|)\), integration
along characteristics and \eqref{eq:taylor} give
\[
  N(a)\le o(a^{m-1})+Ca^{m-1}+CaN(a).
\]
Absorb the last term and take \(a=|s|+Mt\) to obtain \(Dw=O(|x|^{m-1})\) for
\(t\ge0\). Set \(c=\gamma_+(o)=c_+\) and fix \(T>\delta/(1-\delta c)\). Follow the
characteristic \(s_\rho^\prime=\gamma_+(t,s_\rho)\), \(s_\rho(0)=\rho>0\). Since
\(\gamma_+\in C^1\), on \(0\le t\le T\rho\) we have \(s_\rho(t)=\rho+ct+O(\rho^2)\)
uniformly. Thus for small \(\rho\) the endpoint \(P_\rho=(T\rho,s_\rho(T\rho))\) lies
in \(t>\delta s\).

Since \(Df=O(|x|^{m-3})\), we have \(f(t,s_\rho(t))=f(t,\rho+ct)+O(\rho^{m-1})\).
Since \(T>\delta/(1-\delta c)\), the segment \(s=\rho+ct\), \(0\le t\le T\rho\),
contains the entire intersection of this line with \(\Gamma\). Integrating along
\(s_\rho\) and using \eqref{eq:moment} gives
\[
\begin{aligned}
  D_-w(P_\rho)-D_-w(0,\rho)
  &=\frac{b_0}{A^{tt}(o)}\int_{\R}f(t,\rho+ct)\,\dd t+O(\rho^m)\\
  &=\frac{b_0m(m+1)\mathcal Q(-c,1)I_c}{A^{tt}(o)}\rho^{m-1}+O(\rho^m).
\end{aligned}
\]
By \eqref{eq:taylor} the left side is \(o(\rho^{m-1})\), contradicting the nonzero
leading term.
\end{proof}

\section{Construction of the smooth metric}\label{sec:square}

\subsection{Generic conformal perturbations on a square}

Fix \(\omega,\delta_\circ\) as in Theorem~\ref{th:circle}. By \eqref{eq:base} choose
\(\kappa>0\) so small that \(\|g_\kappa-\Eu\|_{C^2(D)}<\delta_\circ/2\). Consider the
conformal metrics
\[
  g_v=e^{2v}g_\kappa,\qquad v\in\mathcal V^2=\{v\in C^2(S^+):\supp v\subset S_0\}.
\]
Extend \(v\) by zero outside \(S^+\). In the closed subspace \(\mathcal V^2\) the
conditions \(\|g_v-\Eu\|_{C^2(D)}<\delta_\circ\) and \(\max_{S_0}K_{g_v}<0\) define
an open neighborhood \(\mathcal U_2\) of zero. Outside \(S_0\) we have
\(K_{g_v}=\kappa P_\circ\). Give \(\mathcal U_\infty=\mathcal U_2\cap C^\infty(S^+)\)
the topology defined by the \(C^k(S^+)\) norms. The sets \(\mathcal U_2\) and
\(\mathcal U_\infty\) depend on \(\kappa\).

For \(M\in\N\) and rational \(\beta_-<\beta_+\), let
\(\mathcal A_{M,\beta_-,\beta_+}\) consist of those \(v\in\mathcal U_2\) for which
some \(z\in C^{4,1}(D)\) satisfies \(\mathcal F_{g_v}(z)=0\) on \(D^\circ\),
\eqref{eq:cone} on \(D\), and
\begin{equation}\label{eq:class}
  \begin{gathered}
  \|z\|_{C^{4,1}(D)}\le M,\qquad E(x),H_{YY}(x)\ge M^{-1}\quad(x\in D),\\
  H(o)((1,\beta_\pm),(1,\beta_\pm))\le-M^{-1}.
  \end{gathered}
\end{equation}

\begin{lemma}\label{lem:classes}
Each \(\mathcal A_{M,\beta_-,\beta_+}\) is relatively closed in \(\mathcal U_2\). If
\(v\in\mathcal U_\infty\) and a \(C^2\) solution of \(\mathcal F_{g_v}(z)=0\)
satisfies \eqref{eq:cone} on \(S^\circ\), then \(v\) belongs to one of these sets,
with \(z|_D\) or \(-z|_D\) satisfying \eqref{eq:class}.
\end{lemma}
\begin{proof}
By the Arzel\`a--Ascoli theorem and lower semicontinuity of the Lipschitz seminorms,
\(\{z:\|z\|_{C^{4,1}(D)}\le M\}\) is compact in \(C^4(D)\). If
\(v_i\in\mathcal A_{M,\beta_-,\beta_+}\) and \(v_i\to v\) in \(\mathcal U_2\), the
connection coefficients and curvatures of \(g_{v_i}\) converge uniformly to those of
\(g_v\). Pass to a \(C^4\)-convergent subsequence of the corresponding solutions. The
bounds in \eqref{eq:class} preserve \(E>0\) and \(H_{YY}>0\), so the limit satisfies
the Darboux equation and the conditions in \eqref{eq:cone} and \eqref{eq:class}.

For \(v\in\mathcal U_\infty\), choose the sign of \(z\) so that \(H_{YY}>0\). Since
\(K_{g_v},E>0\) on \(\partial D\), Theorem~\ref{th:circle}\,\ref{it:smooth} gives
smoothness of \(z\) near \(D\). As \(\det H(o)<0\), choose rational \(\beta_\pm\)
with \(m_-<\beta_-<\beta_+<m_+\). Then \(H(o)((1,\beta_\pm),(1,\beta_\pm))<0\). Since
\(D\) is compact, \eqref{eq:class} holds for large \(M\).
\end{proof}

\begin{proposition}\label{prop:square}
For each such \(\kappa\) there is a dense \(G_\delta\) set
\(\mathcal G\subset\mathcal U_\infty\) such that for every \(v\in\mathcal G\) the
equation \(\mathcal F_{g_v}(z)=0\) on \(S^\circ\) has no \(C^2\) solution satisfying
\eqref{eq:cone}. Given an integer \(k\ge2\) and \(\epsilon_0>0\), one can choose
\(\kappa>0\) and then \(v\) in the corresponding \(\mathcal G\) with
\(\|g_v-\Eu\|_{C^k(S^+)}<\epsilon_0\).
\end{proposition}
\begin{proof}
Fix \(\mathcal A=\mathcal A_{M,\beta_-,\beta_+}\), \(v_0\in\mathcal U_\infty\) and an
integer \(k\ge2\). Set \(t=Y-\beta_-X\), \(s=X\) and \(\delta=\beta_+-\beta_-\). In
\eqref{eq:wedge} choose an integer \(m\ge8\) with \(m>k\). Take
\(\chi_0\in C_c^\infty(S_0^\circ)\) equal to one near \(o\) and set
\[
  h=\chi_0\Phi,\qquad \widehat v=v_0+\varepsilon h,\qquad g_{\widehat v}=e^{2\varepsilon h}\bar g,\qquad \bar g=g_{v_0}.
\]
By \eqref{eq:wedge}, \(h\in C^{m-1,1}\) and \(h\) is smooth off \(o\). As
\(\varepsilon\to0\), \(\widehat v\to v_0\) in \(C^k(S^+)\), so for small
\(\varepsilon\ne0\) we have \(\widehat v\in\mathcal U_2\).

Suppose \(\widehat v\in\mathcal A\) and let \(z\) be a corresponding solution. By
\eqref{eq:class}, \(E,H_{YY}>0\) on \(D\), and \(K_{g_{\widehat v}}(o)<0\) gives
\(\det H(o)<0\). The inequalities at \(o\) in \eqref{eq:class} imply
\(m_-<\beta_-<\beta_+<m_+\). Since \(\widehat v\in\mathcal U_2\),
\(z\in C^{4,1}(D)\), and \(g_{\widehat v}=\bar g\) on \(t\le0\) and on
\(t\ge\delta s\), Theorem~\ref{th:circle}\,\ref{it:rough} and
Lemma~\ref{lem:propagate} give \(C^m\) regularity up to both lines from the indicated
sides. As \(H_{ss}(o)<0\) and \(\det H(o)<0\), the linearization at the origin is
strictly hyperbolic in \(t\). By \eqref{eq:speeds},
\[
  1-\delta c_\pm=\frac{m_\pm-\beta_+}{m_\pm-\beta_-}>0.
\]
Proposition~\ref{prop:jets} rules out this regularity. Thus
\(\widehat v\notin\mathcal A\). Fix such an \(\varepsilon\). As \(\tau\downarrow0\),
the mollifications satisfy \(J_\tau h\to h\) in \(C^k\) and, since
\(\supp h\Subset S_0^\circ\), remain supported in \(S_0\). By
Lemma~\ref{lem:classes}, \(\mathcal U_2\setminus\mathcal A\) is relatively open in
the \(C^2\) topology and contains \(\widehat v\). Thus for small \(\tau\) we have
\(v_0+\varepsilon J_\tau h\in\mathcal U_\infty\setminus\mathcal A\).

Choosing \(|\varepsilon|\) and then \(\tau\) small gives arbitrary \(C^k\) accuracy.
Thus \(\mathcal U_\infty\setminus\mathcal A\) is dense, and Lemma~\ref{lem:classes}
gives openness. The space \(\mathcal U_\infty\) is open in the Fr\'echet space
\(\mathcal V^2\cap C^\infty(S^+)\). By the Baire category theorem the countable
intersection
\(\mathcal G=\bigcap_{\mathcal A}(\mathcal U_\infty\setminus\mathcal A)\) is dense.
Lemma~\ref{lem:classes} excludes the stated solutions. For the last assertion, use
\eqref{eq:base} to make \(\|g_\kappa-\Eu\|_{C^k(S^+)}<\epsilon_0/2\) and then choose
\(v\in\mathcal G\) sufficiently close to zero by density.
\end{proof}

\subsection{Gluing the metrics near the origin}\label{sec:germ}

\begin{lemma}\label{lem:background}
On \(\Omega=(-1,1)^2\) there is a smooth metric \(g_B\) with
\(j_o^\infty g_B=j_o^\infty\Eu\) whose Gaussian curvature is negative precisely on
the union of the open disks
\[
  \mathcal D_j=B((2^{-j},0),2^{-j-4}),\qquad j\ge1,
\]
and zero elsewhere.
\end{lemma}
\begin{proof}
Choose \(\eta_j\in C^\infty(\Omega)\) positive in \(\mathcal D_j\) and zero
elsewhere. Multiply it by a positive constant so that
\(\|\eta_j\|_{C^j(\Omega)}<2^{-j}\). Then \(\eta=\sum_j\eta_j\) converges uniformly
with all derivatives and \(j_o^\infty\eta=0\). Set
\[
  a_B(X,Y)=1+\int_0^Y(Y-u)\eta(X,u)\,\dd u,\qquad g_B=a_B^2\,\dd X^2+\dd Y^2.
\]
From \(\partial_{YY}a_B=\eta\ge0\) and the initial data \(a_B(X,0)=1\),
\(\partial_Ya_B(X,0)=0\) we get \(a_B\ge1\) and \(j_o^\infty(a_B-1)=0\). Thus
\(K_{g_B}=-(\partial_{YY}a_B)/a_B=-\eta/a_B\) has the required sign.
\end{proof}

\begin{lemma}\label{lem:boxes}
Let \(g_B\) be the metric constructed in Lemma~\ref{lem:background}.
Fix a finite family of rotations \(\mathcal O\subset\operatorname{SO}(2)\). The flat
open set
\(\Omega_{\mathrm f}=\Omega\setminus(\{o\}\cup\bigcup_j\overline{\mathcal D_j})\)
contains pairwise disjoint compact coordinate squares \(\varphi_n(S^+)\), where each
\(\varphi_n\) is a diffeomorphism from a neighborhood of \(S^+\) onto its image in
\(\Omega_{\mathrm f}\), with \(\varphi_n^*g_B=\lambda_n^2\Eu\) and
\(0<\lambda_n<1/n\). There is a smooth \(g_B\)-orthonormal frame
\(E_B(x)\colon\R^2\to T_x\Omega\) such that for every \(j\ge1\), every
\(b\in\partial\mathcal D_j\) and every \(O\in\mathcal O\), there is a subsequence
along which, in fixed coordinates and uniformly on \(S^+\),
\[
  \varphi_n\longrightarrow b,\qquad \lambda_n^{-1}\dd\varphi_n\longrightarrow E_B(b)O.
\]
\end{lemma}
\begin{proof}
Take \(E_B=(a_B^{-1}\partial_X,\partial_Y)\). List a countable dense subset of
\((\bigcup_j\partial\mathcal D_j)\times(\mathcal O\cup\{\Id\})\) as \((b_n,O_n)\),
repeating each pair infinitely often. Each closed disk is isolated from the others
and from \(o\). Since the finitely many preceding squares are compact in
\(\Omega_{\mathrm f}\), choose \(x_n\in\Omega_{\mathrm f}\) outside them with
\(|x_n-b_n|<1/n\).

By flatness, \(E_B(x_n)O_n\) extends to a parallel frame near \(x_n\). The parallel
fields commute and hence give Euclidean coordinates with inverse \(\psi_n\)
satisfying \(\psi_n(0)=x_n\) and \(\dd\psi_n(0)=E_B(x_n)O_n\). Set
\(\varphi_n(u)=\psi_n(\lambda_n u)\). By continuity, choose \(0<\lambda_n<1/n\) so
the new square avoids all previous ones and
\(\|\varphi_n-x_n\|_\infty+\|\lambda_n^{-1}\dd\varphi_n-E_B(x_n)O_n\|_\infty<1/n\).
Pass to a subsequence with \((b_n,O_n)\to(b,O)\).
\end{proof}

\begin{proof}[Proof of Theorem~\ref{th:main}]
For a rank-one symmetric form, taking the first axis in its kernel gives
\(|h_{11}|+|h_{12}|<\omega|h_{22}|\). The resulting open sets cover the compact set
of unit rank-one symmetric forms, so finitely many rotations \(\mathcal O\) suffice.

Fix \(\varphi_n,\lambda_n\) from Lemma~\ref{lem:boxes}. Choose
\(\chi_{\mathrm b}\in C_c^\infty((-4,4)^2)\) with \(0\le\chi_{\mathrm b}\le1\), equal
to one near \(S\). Apply Proposition~\ref{prop:square} with \(k=\max(2,n)\) to choose
a metric \(g^{(n)}=e^{2v_n}g_{\kappa_n}\) so close to \(\Eu\) that, after extension
by zero,
\[
  B_n=(\varphi_n^{-1})^*\bigl[\lambda_n^2\chi_{\mathrm b}(g^{(n)}-\Eu)\bigr],\qquad \|B_n\|_{C^n(\Omega)}<2^{-n}.
\]
For fixed \(\varphi_n,\lambda_n\), the operation is continuous in \(C^n\) since
\(\supp\chi_{\mathrm b}\Subset(S^+)^\circ\). For each \(k\ge1\), the tail
\(\sum_{n\ge k}B_n\) converges in \(C^k\). Thus \(g=g_B+\sum_n B_n\) is smooth. Each
\(B_n\) is supported away from \(o\) and the closed disks, so termwise
differentiation gives identical jets of \(g\) and \(g_B\) there. By disjointness,
\[
  \varphi_n^*g=\lambda_n^2\bigl[(1-\chi_{\mathrm b})\Eu+\chi_{\mathrm b}g^{(n)}\bigr].
\]
Hence \(g\) is positive definite and near \(S\) we have
\(\varphi_n^*g=\lambda_n^2g^{(n)}\). Since \((2,0)\in S^\circ\setminus S_0\),
\eqref{eq:base} and \eqref{eq:scaling} give
\(K_g(\varphi_n(2,0))=3\kappa_n/\lambda_n^2>0\). By Lemma~\ref{lem:boxes}, points
with \(K_g>0\) approach every point of every \(\partial\mathcal D_j\). On each
\(\mathcal D_j\), \(K_g<0\). Letting \(j\to\infty\) gives both signs in every
neighborhood of \(o\).

Suppose a coordinate disk about \(o\) admits a \(C^2\) isometric immersion \(I\). For
large \(j\) it contains \(\overline{\mathcal D_j}\). Since \(K_g=0\) on
\(\partial\mathcal D_j\), Lemma~\ref{lem:gauss} gives \(b\in\partial\mathcal D_j\)
with \(\operatorname{rank}\II(b)=1\). For \(z=\langle I,N(b)\rangle\) we have
\(\dd z(b)=0\) and \(H(b)=\II(b)\). Choose \(O\in\mathcal O\) so that
\((h_{ij})=(E_B(b)O)^*H(b)\) satisfies the strict inequality.

Along the corresponding subsequence of Lemma~\ref{lem:boxes}, the squares
\(\varphi_n(S^+)\) lie in the domain of \(I\) for large \(n\). Then
\(\lambda_n^{-1}I\circ\varphi_n\) induces \(g^{(n)}\) near \(S\). Set
\(z_n=\lambda_n^{-1}z\circ\varphi_n\) and \(L_n=\lambda_n^{-1}\dd\varphi_n\).
The conditions on \(H\) in \eqref{eq:cone} are homogeneous, so we divide the
Hessian of \(z_n\) by \(\lambda_n\). By \eqref{eq:scaling}, for standard basis
vectors \(e_i,e_j\) we have uniformly on \(S\)
\[
  \begin{gathered}
  |\dd z_n|_{g^{(n)}}=|\dd z|_g\circ\varphi_n\longrightarrow0,\\
  \lambda_n^{-1}(\nabla^2_{g^{(n)}}z_n)_x(e_i,e_j)
  =H_{\varphi_n(x)}(L_n(x)e_i,L_n(x)e_j)\longrightarrow h_{ij}.
  \end{gathered}
\]
By the strict inequality and \(\lambda_n>0\), for large \(n\) the height \(z_n\)
satisfies \eqref{eq:cone} on \(S^\circ\). Lemma~\ref{lem:gauss} gives
\(\mathcal F_{g^{(n)}}(z_n)=0\), contradicting the choice of model in
Proposition~\ref{prop:square}.
\end{proof}

\begin{corollary}\label{cor:closed}
Let \(M\) be a smooth closed surface and \(p\in M\). There exists a \(C^\infty\)
Riemannian metric \(g\) on \(M\) admitting no \(C^2\) isometric immersion into \(\R^3\)
on any neighborhood of \(p\). In suitable local coordinates centered at \(p\), \(g\)
agrees with the Euclidean metric to infinite~order~at~\(p\).
\end{corollary}

\begin{proof}
In a chart sending \(p\) to \(o\), pull back the metric of Theorem~\ref{th:main}. A
smooth cutoff supported in the chart and equal to one near \(p\) gives a convex
combination with any smooth background metric, preserving the germ at \(p\).
\end{proof}

\appendix

\section{A sign identity for a three-edge tree}\label{sec:tree}

Write \(B_R=B(o,R)\) for the Euclidean disk of radius \(R\). For \(-1<c<-0.8\),
let \(T_0\) consist of the portions in \(\overline B_1\) of the rays from
\((c,0)\) in the directions \((-1,0)\) and \((1/2,\pm\sqrt3/2)\).
If \(k\) denotes the integer in~\cite[Lemma~2.1]{NadirashviliYuan2002}, the choice
\(c=-0.8-e^{-k}/10\) gives the tree in~\cite[Lemma~2.2]{NadirashviliYuan2002}.
Denote Euclidean arclength by \(\dd\ell\).

\begin{proposition}\label{prop:tree}
If \(v\in C_c^\infty(B_{1.1})\), \(\Delta v\ge0\) in \(B_1\), and \(v=0\) on
\((B_{1.1}\setminus B_1)\cap\{X<0.9\}\),
then \(\int_{T_0}v\,\dd\ell\ge0\). For every \(\tau>0\) the length of this fixed tree
in \(e^{2\tau
v}\Eu\) is at least its Euclidean length.
\end{proposition}
\begin{proof}
Extend \(v\) by zero and put
\[
  L_0(X,Y)=\max\bigl\{0,\ \frac{-\sqrt3(X-c)+Y}{2},\ \frac{-\sqrt3(X-c)-Y}{2}\bigr\}.
\]
The gradients on the three sectors are \(0\), \((-\frac{\sqrt3}{2},\frac12)\), and
\((-\frac{\sqrt3}{2},-\frac12)\). Their pairwise differences have length one and are
normal to the respective interfaces. Convexity gives a jump of \(+1\) in the normal
derivative across each interface. Integration by parts on the sectors shows that
\(\Delta L_0\) is arclength measure on the three rays. The flux of the bounded
gradient across a circle of radius \(r\) about the vertex is \(O(r)\), so there is no
point mass.

On \(B_{1.1}\cap\{X\ge0.9\}\) we have \(\sqrt3(X-c)>1.7\sqrt3>1.1\ge|Y|\).
Thus \(L_0\) vanishes near this set. On the rest of \(B_{1.1}\setminus B_1\)
we have \(v=0\). Hence only the portions of the rays in \(\overline B_1\)
contribute to the pairing, and \(L_0\Delta v=0\) outside \(B_1\). Therefore
\[
  \int_{T_0}v\,\dd\ell=\langle\Delta L_0,v\rangle
  =\int_{B_1}L_0\,\Delta v\,\dd X\,\dd Y\ge0 .
\]
This rules out the strict negative integral in~\cite[Lemma~2.2]{NadirashviliYuan2002}
under its stated assumptions. Since
the line element for \(e^{2\tau v}\Eu\) on the tree is \(e^{\tau v}\dd\ell\), its
length satisfies
\begin{equation*}
  \int_{T_0} e^{\tau v}\,\dd\ell
  \ge\int_{T_0}(1+\tau v)\,\dd\ell
  \ge\int_{T_0}\dd\ell .\qedhere
\end{equation*}
\end{proof}

\bigskip
\noindent\textbf{Acknowledgments.} This work is partially supported by the National Natural
Science Foundation of China (Grant Nos. 12671062, 12571055).

\medskip
\noindent\textbf{AI use disclosure.} {\small The authors gradually guided ChatGPT (OpenAI) to
obtain the main conclusions of this paper and the initial proofs, and then guided ChatGPT
to simplify and revise the proofs to their current form. We also used it as an aid in the
final editing and writing of the article. The authors take responsibility for the
correctness and content of the article.\par}

\end{document}